\documentclass[12pt]{amsart}

\newif\ifshowlabels
\newif\ifshownotes
\showlabelsfalse
\shownotesfalse

\newlength{\leftmarg}  
\newlength{\rightmarg} 
\ifshowlabels   \fi
\ifshownotes   \fi
\usepackage[
  a4paper,
  margin=2.5cm,
  left=\leftmarg,
  right=\rightmarg,
  paperwidth=\dimexpr 16cm+\leftmarg+\rightmarg\relax,
  marginparwidth=5.2cm,
  marginparsep=0.5cm,
  asymmetric,
]{geometry}
\usepackage[T1]{fontenc}
\usepackage[english]{babel}
\usepackage{csquotes}
\usepackage{amsmath,amsthm}
\usepackage{newtxtext,newtxmath}
\usepackage{mathtools}
\usepackage{microtype}

\usepackage{graphicx}
\usepackage{xcolor}
\usepackage{tikz}
\usepackage{tikz-cd}
\usetikzlibrary{babel}
\usepackage[shortlabels]{enumitem}

\usepackage[
  backend=biber,
  style=alphabetic,
  natbib=true,
  maxnames=50,
  minalphanames=4,
  maxalphanames=4,
  sortcase=false,
  giveninits=true,
]{biblatex}
\AtEveryBibitem{\clearlist{language}\clearfield{urlyear}}
\AtEveryBibitem{\ifentrytype{unpublished}{\clearfield{month}\clearfield{day}}{}}
\defbibheading{bibliography}[\refname]{\section*{#1}}

\appto{\biburlsetup}{\sloppy}

\ifshowlabels
  \usepackage[notref,notcite,color]{showkeys}
  \colorlet{refkey}{gray}
  \colorlet{labelkey}{gray}
  
\fi

\ifshownotes
  \usepackage[colorinlistoftodos,textsize=scriptsize]{todonotes}
  \renewcommand{\listoftodos}[1][Open comments]{\csname @starttoc\endcsname{tdo}{#1}}
\else
  \usepackage[disable]{todonotes}
\fi
\setuptodonotes{linecolor=gray, bordercolor=gray}
\NewDocumentCommand{\DF}{O{}m}{\todo[color=blue!15,author=DF,#1]{#2}}
\NewDocumentCommand{\XY}{O{}m}{\todo[color=orange!25,author=XY,#1]{#2}}

\usepackage[
  colorlinks=true,
  linkcolor=blue!50!black,
  citecolor=green!40!black,
  urlcolor=blue!50!black,
  bookmarksnumbered=true,
]{hyperref}
\usepackage[capitalise,nameinlink,noabbrev]{cleveref}

\NewDocumentCommand{\SetCrefType}{m}{\AddToHook{env/#1/begin}{\crefalias{theorem}{#1}}}

\theoremstyle{plain}
\newtheorem{theorem}{Theorem}

\newtheorem{lemma}[theorem]{Lemma}

\theoremstyle{definition}

\newtheorem{remark}[theorem]{Remark}

\newtheoremstyle{questionstyle}{}{}{}{}{\itshape}{.}{.5em}{}
\theoremstyle{questionstyle}

\crefname{construction}{Construction}{Constructions}
\crefname{notation}{Notation}{Notations}
\crefname{convention}{Convention}{Conventions}
\crefname{question}{Question}{Questions}

\SetCrefType{proposition}  \SetCrefType{lemma}     \SetCrefType{corollary}
\SetCrefType{definition}   \SetCrefType{construction}
\SetCrefType{notation}     \SetCrefType{convention}
\SetCrefType{remark}       \SetCrefType{example}   \SetCrefType{question}
\crefformat{enumi}{#2#1#3}
\Crefformat{enumi}{#2#1#3}
\crefformat{equation}{(#2#1#3)}
\Crefformat{equation}{(#2#1#3)}
\crefrangeformat{equation}{(#3#1#4)--(#5#2#6)}

         \renewcommand{\phi}{\varphi}
     \renewcommand{\theta}{\vartheta}
 \renewcommand{\epsilon}{\varepsilon}

\newcommand{\FF}{\mathbb{F}}

\DeclareMathOperator{\perf}{perf}

\renewcommand{\to}[1][]{\xrightarrow{\ #1\ }}

\hypersetup{
  pdftitle={A Cartier smooth algebra with non-flat Frobenius},
  pdfauthor={Daniel Fink},
}

\title{A Cartier smooth algebra with non-flat Frobenius}
\author{Daniel Fink}
\date{\today}

\begin{document}

\begin{abstract}
  For every prime $p$, we construct a Cartier smooth $\FF_p$-algebra whose Frobenius endomorphism is not flat, answering a question raised by Mathew in the negative. To this end, we show that for a surjective map $R\to S$ of Cartier smooth $\FF_p$-algebras with kernel $I$, the fiber product $A=R\times_S R$ is Cartier smooth if and only if $I^2=I$. If, in addition, $R$ is an integral domain and has a flat Frobenius, then the Frobenius of $A$ is flat if and only if $I^{[p]}=I$.
\end{abstract}

\maketitle
Fix a prime $p$. Following Kelly and Morrow \cite[\S 2]{KM21}, we call an $\FF_p$-algebra $A$ \emph{Cartier smooth} if $L_{A/\FF_p}$ is a flat $A$-module concentrated in degree zero and the inverse Cartier map
\[
  C_A^{-1}\colon \Omega_{A/\FF_p}^i \longrightarrow H^i(\Omega_{A/\FF_p}^\bullet)
\]
is an isomorphism for all $i\geq 0$. The notion admits a relative version due to Bouis \cite[Definition~1.1]{Bou23} and, for quasisyntomic $\FF_p$-algebras, coincides with Bhatt and Mathew's $F$-smoothness \cite[Proposition~4.14]{BM23}.

Two important classes of Cartier smooth $\FF_p$-algebras are regular noetherian $\FF_p$-algebras \cite[\S 9.5]{BLM21} and, by results of Gabber and Gabber--Ramero, valuation rings of characteristic $p$ \cite[Theorems~3.1 and~3.3]{KST21}. In both cases, the Frobenius endomorphism is flat, by Kunz's theorem \cite{Kun69} and a result of Datta and Smith \cite[Theorem~3.1]{DS16}, respectively.

This leads to the question, raised by Mathew in \cite[Remark~4.20]{Mat22}, of whether Cartier smoothness implies flatness of the Frobenius endomorphism. The purpose of this note is to give a negative answer.

\begin{theorem}
  \label{thm:main-result}
  There exists a Cartier smooth $\FF_p$-algebra $A$ with non-flat Frobenius endomorphism.
\end{theorem}

Before proving this theorem, we establish the following lemmas.

\begin{lemma}
  \label{lem:main-lemma}
  Let $R \to S$ be a surjective map of Cartier smooth $\FF_p$-algebras with kernel $I$. Set $A=R\times_{S} R$. Then the following statements are equivalent.
  \begin{enumerate}
    \item $A$ is Cartier smooth.
    \item $L_{A/\FF_p}$ is a flat $A$-module concentrated in degree $0$.
    \item $\Omega_{A/\FF_p}^1$ is a flat $A$-module.
    \item The ideal $I$ is idempotent, that is, $I^2=I$.
    \item The cotangent complex $L_{S/R}$ is acyclic.
  \end{enumerate}
\end{lemma}
\begin{proof}
  The implications (1) $\implies$ (2) $\implies$ (3) are immediate. Suppose that (3) holds. Since the projection $A\to R$ onto the first component admits the diagonal as a section, the sequence
  \[
    0 \to I/I^2 \to \Omega_{A/\FF_p}^1 \otimes_A R \to \Omega_{R/\FF_p}^1 \to 0
  \]
  is split exact by \cite[\href{https://stacks.math.columbia.edu/tag/02HP}{Tag 02HP}]{stacks-project}. Hence, $I/I^2$ is a flat $R$-module, so the map $I\otimes_R I/I^2 \to I/I^2$ induced by the inclusion $I\subset R$ is injective. As this map is also zero, its source and hence $I/I^2\otimes_R I/I^2$ vanish. Since $R$ is Cartier smooth and hence reduced, and $I/I^2$ is flat over $R$, it follows from Lazard's theorem \cite[\href{https://stacks.math.columbia.edu/tag/058G}{Tag 058G}]{stacks-project} that $I/I^2=0$, proving (4).

  To see that (4) implies (5), suppose that $I$ is idempotent. Since $L_{R/\FF_p}$ and $L_{S/\FF_p}$ are flat modules concentrated in degree zero, the transitivity cofiber sequence
  \[
    L_{R/\FF_p}\otimes_R^L S \to L_{S/\FF_p} \to L_{S/R}
  \]
  shows that $L_{S/R}$ is concentrated in degrees $-1$ and $0$. Moreover, by surjectivity of $R\to S$, we have
  \[
    H^0(L_{S/R})=0 \qquad\text{and}\qquad
    H^{-1}(L_{S/R})\cong I/I^2=0
  \]
  by \cite[\href{https://stacks.math.columbia.edu/tag/08RA}{Tag 08RA}]{stacks-project}. Hence, $L_{S/R}$ is acyclic.

  We next show that (5) implies (2). Suppose $L_{S/R}\simeq 0$. We show that the cotangent complex $L_{A/R}$ of the diagonal is acyclic. The desired statement then follows from the flatness of $L_{R/\FF_p}$ and the cofiber sequence of cotangent complexes associated to $\FF_p \to R \to A$.

  Consider the short exact sequence of $A$-modules
  \begin{equation}\label{eq:fiber-product-exact-sequence}
    0 \to A \xrightarrow{(a,b)\mapsto(a,b)} R \oplus R
    \xrightarrow{(a,b)\mapsto\overline{b-a}} S \to 0.
  \end{equation}
  Applying $L_{A/R}\otimes^L_A -$ yields a cofiber sequence
  \[
    L_{A/R} \to
    L_{A/R}\otimes_A^L R_1 \oplus L_{A/R}\otimes_A^L R_2
    \to L_{A/R}\otimes_A^L S,
  \]
  where we write $R_1$ for the ring $R$ regarded as an $A$-algebra via the projection onto the first component and $R_2$ for the same ring regarded as an $A$-algebra via the projection onto the second component. It therefore suffices to establish the equivalences
  \[
    L_{A/R}\otimes_A^L R_1 \simeq 0, \qquad
    L_{A/R}\otimes_A^L R_2 \simeq 0, \qquad \text{and} \qquad
    L_{A/R}\otimes_A^L S \simeq 0.
  \]
  The first two equivalences are proved analogously, and the third follows from the first since the map $A \to S$ factors through the projection $A \to R_1$. Thus, it suffices to prove the first equivalence. As the composite $R\to A \to R_1$ is the identity of $R$, the transitivity cofiber sequence reduces the assertion to showing that $L_{R_1/A}\simeq 0$.

  This follows from \cite[Remark~27]{Tam18}, applied to the defining pullback square of $A$, since the multiplication map $S\otimes_R^L S\to S$ is an equivalence. Indeed, by surjectivity of $R\to S$, the multiplication map induces an isomorphism on $H^0$, so by \cite[Corollary~25.3.6.6]{Lur18}, it suffices to observe that
  \[
    L_{S/S\otimes^L_R S}\simeq L_{S/R}[1]\simeq 0.
  \]

  It only remains to show that the equivalent statements (2)--(5) imply (1). We argue as in the proof of \cite[Theorem~3.1]{Bou23}. By (5) and the proof of (5) $\implies$ (2), both $L_{A/R}$ and $L_{S/R}$ are acyclic. Consequently, the canonical maps
  \[
    \Omega_{R/\FF_p}^i\otimes_R A \xrightarrow{\sim} \Omega_{A/\FF_p}^i
    \qquad\text{and}\qquad
    \Omega_{R/\FF_p}^i\otimes_R S \xrightarrow{\sim} \Omega_{S/\FF_p}^i
  \]
  are isomorphisms for all $i\geq 0$. By Lazard's theorem, the flatness of $\Omega_{R/\FF_p}^1$ implies that of all its exterior powers. Thus, tensoring \cref{eq:fiber-product-exact-sequence} over $R$ with $\Omega_{R/\FF_p}^i$ yields a short exact sequence
  \[
    0 \to \Omega_{A/\FF_p}^i \to \Omega_{R/\FF_p}^i \oplus \Omega_{R/\FF_p}^i \to \Omega_{S/\FF_p}^i \to 0
  \]
  for every $i\geq 0$. The first map is induced by the two projections $A\to R$ and the second is the difference of the maps induced by $R\to S$. In particular, both maps commute with the de Rham differentials, yielding a short exact sequence of complexes
  \[
    0 \to \Omega_{A/\FF_p}^\bullet \to \Omega_{R/\FF_p}^\bullet \oplus \Omega_{R/\FF_p}^\bullet \to \Omega_{S/\FF_p}^\bullet \to 0.
  \]
  Since $R\to S$ is surjective, so is the induced map $\Omega_{R/\FF_p}^i\to\Omega_{S/\FF_p}^i$ for every $i\geq 0$. By naturality of the inverse Cartier map and Cartier smoothness of $R$ and $S$, the same holds for the induced map $H^i(\Omega_{R/\FF_p}^\bullet)\to H^i(\Omega_{S/\FF_p}^\bullet)$. Consequently, all connecting homomorphisms in the long exact cohomology sequence associated with the above short exact sequence of complexes vanish. Thus, by naturality of the inverse Cartier map, we obtain a commutative diagram
  \[
    \begin{tikzcd}
      0 \arrow[r] & \Omega_{A/\FF_p}^i \arrow[r] \arrow[d,"C_A^{-1}"] &
      \Omega_{R/\FF_p}^i \oplus \Omega_{R/\FF_p}^i \arrow[r] \arrow[d,"C_R^{-1}\oplus C_R^{-1}"] &
      \Omega_{S/\FF_p}^i \arrow[r] \arrow[d,"C_S^{-1}"] & 0 \\
      0 \arrow[r] & H^i(\Omega_{A/\FF_p}^\bullet) \arrow[r] &
      H^i(\Omega_{R/\FF_p}^\bullet) \oplus H^i(\Omega_{R/\FF_p}^\bullet) \arrow[r] &
      H^i(\Omega_{S/\FF_p}^\bullet) \arrow[r] & 0
    \end{tikzcd}
  \]
  with exact rows. Since the middle and right vertical maps are isomorphisms by Cartier smoothness of $R$ and $S$, so is the left vertical map. This proves (1).
\end{proof}

\begin{lemma}
  \label{lem:flat-frobenius}
  Let $R$ be an integral domain of characteristic $p$ with flat Frobenius, and let $I\subset R$ be an ideal. Set $A=R\times_{R/I} R$. Then the following statements are equivalent.
  \begin{enumerate}
    \item The Frobenius of $A$ is flat.
    \item The ideal $I$ is generated by its $p$th powers, that is, $I^{[p]}:=F(I)R=I$.
    \item The diagonal $R \to A$ is relatively perfect, that is, $F_{A/R}$ is an isomorphism.
  \end{enumerate}
\end{lemma}
\begin{proof}

  Suppose first that $F_A$ is flat. By the description
  \[
    A=\{(a,b)\in R\times R\mid b-a\in I\},
  \]
  every element $r\in I$ gives rise to an element $(r,0)\in A$, whose annihilator is precisely $0\times I$ whenever $r\neq 0$, since $R$ is an integral domain.
  If $I=0$, there is nothing to show. Otherwise, choose a nonzero element $r\in I$ and set $a=(r,0)$. Applying $-\otimes_{A,F}A$ to the exact sequence
  \[
    0\to 0\times I \to A \xrightarrow{a\cdot} A
  \]
  yields the equality
  \[
    0\times I^{[p]}=\mathrm{Ann}_A(a^p)=0\times I,
  \]
  and hence $I^{[p]}=I$.

  Next, suppose that $I^{[p]}=I$. View $A$ as an $R$-algebra via the diagonal. The identification of $R$-modules $A\cong R\oplus I$ given by $(a,b)\mapsto(a,b-a)$ identifies the underlying $R$-module homomorphism of the relative Frobenius with
  \[
    F_{A/R}\colon R\oplus (I\otimes_{R,F}R)\to R\oplus I,
    \quad (a,b\otimes c)\mapsto(a,b^pc).
  \]
  By the flatness of $F_R$, this map is injective with image $R\oplus I^{[p]}$. Hence $F_{A/R}$ is an isomorphism by assumption, proving that (2) implies (3).

  Finally, suppose that $F_{A/R}$ is an isomorphism. Since $F_R$ is flat and flatness is stable under base change, $F_A$ is flat. This proves that (3) implies (1).
\end{proof}

\begin{proof}[Proof of \cref{thm:main-result}]
By \cref{lem:main-lemma} and \cref{lem:flat-frobenius}, it suffices to construct a surjective map $R\to S$ of Cartier smooth $\FF_p$-algebras, where $R$ is an integral domain with flat Frobenius and the kernel $I$ satisfies
\[
  I^2=I \qquad\text{and}\qquad I^{[p]}\subsetneq I.
\]

For $n\ge 0$, set $R_n=\FF_p[x_w\mid w\in\{0,1\}^n]$, and let $I_n\subset R_n$ be the kernel of the projection $R_n\to\FF_p$ sending each variable to $0$. The maps $R_n\to R_{n+1}$ sending each $x_w$ to the product $x_{w0}\cdot x_{w1}$ induce a directed system of short exact sequences
\[
  0\longrightarrow I_n\longrightarrow R_n\longrightarrow\FF_p\longrightarrow 0,
\]
whose colimit we denote by
\[
  0\longrightarrow I\longrightarrow R\longrightarrow\FF_p\longrightarrow 0.
\]
As a filtered colimit of Cartier smooth integral domains with flat Frobenius, $R$ is itself a Cartier smooth integral domain with flat Frobenius.

The ideal $I$ is generated by the variables $x_w\in R$, each of which satisfies the relation $x_w=x_{w0}x_{w1}$. Thus, $I^2=I$. On the other hand, for every $n\ge 0$, the image of $x_{\emptyset}\in R_0$ in $R_n$ is the squarefree monomial $\prod_{|w|=n}x_w$, which does not belong to $I_n^{[p]}=(x_w^p\mid w\in\{0,1\}^n)$. Consequently, $x_{\emptyset}\in I\setminus I^{[p]}$.
\end{proof}

\begin{remark}
  Following Mao \cite[Definition~6.20]{Mao25}, we say that the Hodge filtration on the Hodge-completed derived de Rham complex of an $\FF_p$-algebra $A$ \emph{converges universally of index zero} if, for every $i\geq 0$ and every $A$-module $M$, we have
  \[
    M\otimes_A^L \operatorname{Fil}_H^i \widehat{\mathrm{dR}}_{A/\FF_p} \in D^{\geq i}(A),
  \]
  where the $A$-module structure on the filtered pieces is induced by the derived Frobenius.

  By \cite[Lemma~6.23]{Mao25}, the Hodge filtration converges universally of index zero whenever $A$ is Cartier smooth and the modules of exact differential forms
  \[
    B\Omega^i_{A/\FF_p}:=\operatorname{im}\bigl(d\colon\Omega^{i-1}_{A/\FF_p}\to\Omega^i_{A/\FF_p}\bigr)
  \]
  are flat over $A$ via Frobenius for all $i\geq 1$. Since universal convergence of index zero implies flatness of the Frobenius of $A$ by \cite[Lemma~6.22]{Mao25}, \cref{thm:main-result} shows that the additional flatness assumption in \cite[Lemma~6.23]{Mao25} cannot be omitted.

  In fact, for the algebra $A$ constructed in the proof of \cref{thm:main-result}, the module $B\Omega^1_{A/\FF_p}$ already fails to be flat, as follows from the short exact sequence
  \[
    0\to A\xrightarrow{F_A} F_{A,*}A\xrightarrow{d} B\Omega^1_{A/\FF_p}\to 0
  \]
  arising from the inverse Cartier isomorphism in degree zero.
\end{remark}

\begin{remark}
The ideal $ I$ constructed in the proof of \cref{thm:main-result} satisfies the relations
\[
   I^2= I \qquad\text{and}\qquad  I^{[p]}\subsetneq  I,
\]
so that $L_{\FF_p/R}$ is acyclic, whereas the relative Frobenius
\[
  F_{\FF_p/R}\colon R/ I^{[p]} \to \FF_p
\]
is not an isomorphism. This gives another answer to a question of Bhatt \cite[Question~3.9]{Bha12}. An earlier answer is provided by Gabber's construction of a non-reduced $\FF_p$-algebra with trivial cotangent complex \cite[Proposition~0.2]{BhattTrivialCC}. The two examples are related as follows.

Let $R_{\perf}$ denote the colimit perfection of $R$. As a filtered colimit of polynomial rings, $R$ has a faithfully flat Frobenius, and hence the natural map $R\to R_{\perf}$ is faithfully flat as well. Thus, the ring $B=R_{\perf}/ IR_{\perf}$ is equivalent to $\FF_p\otimes^L_R R_{\perf}$. By perfectness of $R_{\perf}$, transitivity and base change yield
\[
  L_{B/\FF_p}\simeq L_{B/R_{\perf}}\simeq 0,
\]
whereas the Frobenius
\[
  F_B\simeq F_{B/R_{\perf}}\simeq F_{\FF_p/R}\otimes_R R_{\perf}
\]
is not injective by faithful flatness of $R\to R_{\perf}$. The ring $B$ is precisely the one constructed in the proof of \cite[Proposition~0.2]{BhattTrivialCC}.
\end{remark}

\begin{remark}
  The ring $R/ I^{[p]}$ appearing as the source of the relative Frobenius $F_{\FF_p/R}$ also occurs in the work of Hebestreit and Scholze \cite[\S 4~(16)]{HS24}, who use it to show that the Frobenius endomorphism of an $\FF_p$-algebra need not induce an isomorphism on its smashing spectrum.
\end{remark}

\section*{Acknowledgements}

I would like to thank Manuel Blickle, Zhouhang Mao, and Georg Tamme for their interest in this work and their stimulating questions. Upon receiving this note, Zhouhang Mao kindly drew my attention to the fact that Ryo Ishizuka and Shubhankar Sahai had announced counterexamples to the same question.

The author acknowledges support from the Deutsche Forschungsgemeinschaft (DFG, German Research Foundation) through the Collaborative Research Centre TRR~326 \textit{Geometry and Arithmetic of Uniformized Structures}, project number 444845124.

\section*{Declaration of AI assistance}

The author used ChatGPT for general mathematical discussions related to the subject of this note and to improve the exposition.

\emergencystretch=1em
\printbibliography
\end{document}